\documentclass[11pt]{article}
\usepackage[T1]{fontenc}
\usepackage{lmodern,amsmath,amssymb,amsthm,mathtools}
\usepackage[letterpaper,top=0.80in,bottom=0.8in,left=0.99in,right=0.99in,headheight=14pt]{geometry}
\usepackage{array,longtable}
\usepackage[final]{microtype}
\usepackage{xcolor,fancyhdr,tikz}
\definecolor{ink}{RGB}{17,46,73}
\definecolor{sea}{RGB}{11,91,94}
\usepackage[colorlinks=true,linkcolor=sea,citecolor=sea,urlcolor=sea,
  pdfauthor={Dylan Adams},
  pdftitle={Nonuniqueness of four-dimensional Ricci flow through a quotient neckpinch}]{hyperref}
\newcommand{\running}{Nonuniqueness of Ricci flow through a quotient neckpinch}
\allowdisplaybreaks[1]
\newcommand{\R}{\mathbb R}
\newcommand{\C}{\mathbb C}
\newcommand{\Z}{\mathbb Z}
\newcommand{\CP}{\mathbb {CP}}
\newcommand{\dd}{\mathrm d}
\newcommand{\eps}{\varepsilon}
\newcommand{\OO}{\mathcal O}

\newcommand{\Scal}{\operatorname{Scal}}
\newcommand{\Ric}{\operatorname{Ric}}
\newcommand{\Rm}{\operatorname{Rm}}

\newcommand{\code}[1]{\textup{\texttt{\small #1}}}
\newcommand{\topic}[1]{\par\vspace{4pt}\noindent{\bfseries\color{ink}#1.}\enspace}
\newtheorem*{mainthm}{Theorem}
\title{Nonuniqueness of four-dimensional Ricci flow through a quotient neckpinch}
\author{Dylan Adams}
\date{}
\begin{document}
\setlength{\abovedisplayskip}{7.5pt plus 1pt minus 2pt}
\setlength{\belowdisplayskip}{7.5pt plus 1pt minus 2pt}
\thispagestyle{plain}
\vspace*{11pt}
\begingroup
\centering
{\LARGE Nonuniqueness of four-dimensional Ricci flow\\[2pt] through a quotient neckpinch\par}
\vspace{14pt}
{\large Dylan Adams\par}
\endgroup
\vspace{8pt}
\begin{abstract}
For each integer $k\geq 3$, we exhibit a smooth warped product metric on
$S^1\times L(k,1)$ whose Ricci flow develops a Type~I quotient neckpinch
at its first singular time $T$. We construct two continuations as
four-dimensional metric Ricci flows in the sense of Haslhofer's
Definition~1.4, interpreted below for a single flow. A marked
isometry on $[0,T]$ intertwines their conjugate heat kernels for all
$0\leq s\leq t\leq T$, yet no time slice after $T$ of one continuation
is homeomorphic to any time slice after $T$ of the other.
As $t\downarrow T$, the rescaled cap metrics at both ends converge in
the pointed smooth sense to Appleton's steady soliton in the smooth
continuation and, equivariantly on the cover, to Bryant's steady soliton
in the cyclic orbifold continuation. This proves Haslhofer's
nonuniqueness conjecture in the sense specified here. At each of the
two tips at time $T$, the unique tangent flow up to isometry is the
shrinking quotient cylinder $\R\times L(k,1)$. We approximate each
tangent flow in these examples separately by smooth Ricci flows on
closed four-manifolds in the measured transport sense described below.

I worked closely with publicly available AI models from Anthropic and
OpenAI to develop the mathematics, write this proof sketch and prove
the precise joint statement in Lean. In the coming months, I plan to post
a revised version with a full proof written entirely by me and an
updated Lean formalization.
\end{abstract}

\section{The two continuations}\label{sec:intro}

For each $k\geq 3$, we consider a Ricci flow on $S^1\times L(k,1)$
which develops a neckpinch at the zero slice $\{0\}\times L(k,1)$,
where we write $S^1=\R/2\pi\Z$. Removing this slice gives us
$(0,2\pi)\times L(k,1)$, and we wish to cap off both ends.

Since the lens space $L(k,1)$ is precisely the quotient of
$S^3\subset\C^2$ by scalar multiplication by the $k$th roots of
unity, we can cap off each end with the quotient of the closed unit ball
by the same action. The image of the center of said ball is an isolated
orbifold point. On the other hand, the Hopf map $S^3\to S^2$ induces a
circle bundle $L(k,1)\to S^2$. By filling in each of the circles by a
disk, we obtain a smooth cap where the centers of the disks form a copy
of $S^2$.

Haslhofer conjectured in \cite[Conjecture~1.9]{has} and
\cite[Conjecture~5.17]{icm} that nonuniqueness occurs for quotient
neckpinches, with the
Bryant soliton modulo $\Z_k$ (see \cite[Appendix~C]{ack} for the soliton)
and Appleton's steady soliton \cite[Theorem~1.2]{app} as cap models.
We realize both continuations by filling the two ends. Furthermore,
the two metric flows in the sense of Bamler \cite[Definition~3.2]{compact}
agree up to \emph{and including} the singular time.

\vfill
\begingroup
\centering
{\small Rutgers University\quad\href{mailto:wda19@math.rutgers.edu}{\color{black}\texttt{wda19@math.rutgers.edu}}\par}
\endgroup

\newpage
\begin{mainthm}
Let an integer $k\geq 3$ be given. Write $P_k=L(k,1)$ and denote
by $\gamma_k$ its round metric of constant sectional curvature one.
There exists an $\alpha\in(0,10^{-4}]$ such that the Ricci flow
$g(t)$ on $S^1\times P_k$ starting from the initial metric
\begin{equation}\label{eq:initial}
 g_0=\dd\theta^2+\bigl(\alpha+\tfrac12(1-\cos\theta)\bigr)\gamma_k
\end{equation}
develops a Type~I neckpinch at its first singular time $T>0$.
The singular set in $S^1\times P_k$ is $\{0\}\times P_k$. At each
point of this set the pointed smooth blow-up limit based there is the
shrinking cylinder $(\R\times P_k,\dd z^2+4(-s)\gamma_k)$, $s<0$.
We call the complement of $\{0\}\times P_k$ the regular band.

There is an $L>0$ such that $g(t)$ admits two continuations on
$[0,T+L)$ as four-dimensional metric Ricci flows in the sense of
Haslhofer \cite[Definition~1.4]{has}, with the interpretation for a
single flow given in Section~\ref{sec:formal}. A single isometry of
metric flows on $[0,T]$ intertwines the conjugate heat kernels from
$t$ to $s$ for all $0\leq s\leq t\leq T$, respecting the identifications
with $g(t)$ before $T$ and the marking of the regular band at $T$.

For $0<a<L$, the slices at time $T+a$ are as follows.
\begin{enumerate}
\setlength{\itemsep}{2pt}
\item[\textup{A.}] The double of the disk bundle of
$\OO_{\CP^1}(-k)$, with both caps modeled on Appleton's
noncollapsed steady soliton.
\item[\textup{B.}] The orbifold $S^4/\Z_k$, with two isolated orbifold
points of order $k$ and both caps modeled on the Bryant soliton modulo
$\Z_k$.
\end{enumerate}
For $T<t<T+L$, \textup{A} is a smooth Ricci flow on the double and
\textup{B} is an orbifold Ricci flow on $S^4/\Z_k$, given by a smooth
$\Z_k$-invariant Ricci flow on $S^4$. Here $\Z_k$ acts on the unit
sphere in $\C^2\times\R$ by scalar multiplication on the first factor.
The equation holds in the smooth local models even at the two poles
\cite[\S\S\,2.1 and 5.2]{klorb}.

For all $a,b\in(0,L)$, the slice of \textup{A} at $T+a$ is not
homeomorphic to the slice of \textup{B} at $T+b$.

On compact subsets of the regular band the metrics $g(t)$ converge
smoothly as $t\uparrow T$ to a metric $g_T$. There are fixed smooth
open embeddings of the band into the double in \textup{A} and of its
cover $(0,2\pi)\times S^3$ into $S^4$ in \textup{B}, both with dense
image. Pulling back by these maps, we obtain in each case a smooth
Ricci flow across $T$ on the band, working on its cover in \textup{B}.
The value at $T$ is $g_T$ in \textup{A} and~its~lift~in~\textup{B}.

To make precise the sense in which the caps are modeled on the two
solitons, put
\begin{equation}\label{eq:lambda}
              \lambda(a)=\frac{a}{|\log a|}
\end{equation}
for small $a>0$. At each end we can choose centers, one at each small
age $a$, so that the metrics at time $T+a$, upon rescaling by
$\lambda(a)^{-1}$, converge smoothly on compact sets in the pointed
sense to the indicated steady metrics as $a\downarrow0$. In \textup{A}
the limit is based on the zero section. In \textup{B} we make the
comparisons equivariantly on the cover, with the Bryant tip as base
point of the limit. For any sufficiently small fixed $\delta>0$,
removing the image of the strip $\delta\leq\theta\leq 2\pi-\delta$
leaves two components, one at each end. The same pointed convergence
holds in each component, with the same choice of centers.
We normalize both solitons by $\Scal+|\nabla f|^2=1$,
where $f$ is the soliton potential.

As $d\downarrow0$, the rescaled flows $d^{-1}g(T+ds)$ converge to
the shrinking cylinder, smoothly on compact subsets of
$\R\times P_k\times(-\infty,0)$. For each such comparison we use
a single spatial chart, independent of $s$, taking $(0,q)$ on the
cylinder to $(0,q)$ on the pinching orbit.

The time-$T$ slice consists of the regular band and two further points,
one tip at each end. In both continuations the tangent flow at each tip
is unique up to isometry and is the shrinking cylinder over $P_k$.
\end{mainthm}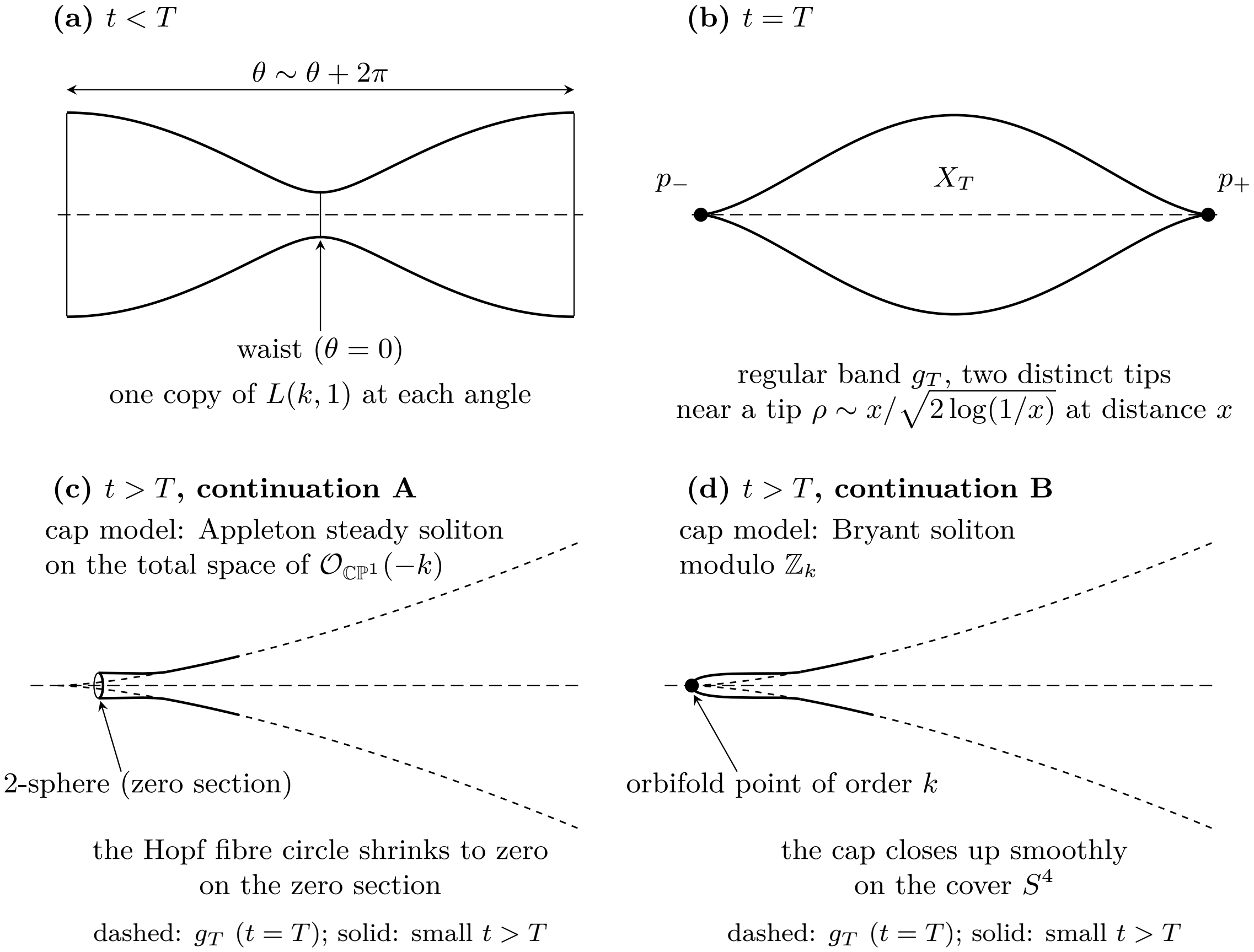
\begin{figure}[t]
\centering
\resizebox{0.92\linewidth}{!}{%
\begin{tikzpicture}[x=1cm,y=1cm,
  prof/.style={line width=0.8pt},
  axis/.style={line width=0.4pt,dash pattern=on 4pt off 2pt},
  sect/.style={line width=0.4pt},
  lab/.style={font=\footnotesize,inner sep=1.5pt},
  ttl/.style={font=\footnotesize\bfseries,anchor=north west}]
\begin{scope}[shift={(0,0)}]
 \node[ttl] at (-3.1,2.45) {(a) $t<T$};
 \draw[axis] (-2.9,0)--(2.9,0);
 \draw[prof] plot[domain=-180:180,samples=70]({\x/180*2.8},{1.1*sqrt(0.05+0.5*(1-cos(\x)))});
 \draw[prof] plot[domain=-180:180,samples=70]({\x/180*2.8},{-1.1*sqrt(0.05+0.5*(1-cos(\x)))});
 \draw[sect] (0,-0.236)--(0,0.236);
 \draw[sect] (-2.8,-1.12)--(-2.8,1.12);
 \draw[sect] (2.8,-1.12)--(2.8,1.12);
 \draw[<->,>=stealth,line width=0.4pt] (-2.8,1.38) to node[lab,above] {$\theta\sim\theta+2\pi$} (2.8,1.38);
 \node[lab] (waist) at (0,-1.5) {waist ($\theta=0$)};
 \draw[->,>=stealth,line width=0.4pt] (waist.north)--(0,-0.28);
 \node[lab,align=center] at (0,-2.0) {one copy of $L(k,1)$ at each angle};
\end{scope}
\begin{scope}[shift={(7.0,0)}]
 \node[ttl] at (-3.1,2.45) {(b) $t=T$};
 \draw[axis] (-2.9,0)--(2.9,0);
 \draw[prof] plot[domain=0:180,samples=80]({\x/180*5.6-2.8},{1.1*(sin(\x))^1.5});
 \draw[prof] plot[domain=0:180,samples=80]({\x/180*5.6-2.8},{-1.1*(sin(\x))^1.5});
 \fill (-2.8,0) circle (2.2pt); \fill (2.8,0) circle (2.2pt);
 \node[lab,anchor=east] at (-2.85,0.35) {$p_-$};
 \node[lab,anchor=west] at (2.85,0.35) {$p_+$};
 \node[lab] at (0,0.4) {$X_T$};
  \node[lab,align=center] at (0,-2.0) {regular band $g_T$, two distinct tips\\ near a tip $\rho\sim x/\sqrt{2\log(1/x)}$ at distance $x$};
\end{scope}
\begin{scope}[shift={(0,-5.2)}]
 \node[ttl] at (-3.1,2.45) {(c) $t>T$, continuation A};
 \node[lab,anchor=north west,align=left] at (-3.1,1.9) {cap model: Appleton steady soliton\\on the total space of $\mathcal O_{\mathbb{CP}^1}(-k)$};
 \begin{scope}[shift={(-2.9,0)}]
 \draw[axis] (-0.3,0)--(5.8,0);
 \draw[line width=0.5pt,dash pattern=on 2pt off 2pt] plot[domain=0:5.8,samples=50]({\x},{1.6*(\x/5.8)^1.5});
 \draw[line width=0.5pt,dash pattern=on 2pt off 2pt] plot[domain=0:5.8,samples=50]({\x},{-1.6*(\x/5.8)^1.5});
 \draw[prof] plot[domain=1.2:2.0,samples=12]({\x},{1.6*(\x/5.8)^1.5});
 \draw[prof] plot[domain=1.2:2.0,samples=12]({\x},{-1.6*(\x/5.8)^1.5});
 \draw[prof] (1.2,0.15) .. controls (1.0,0.12) and (0.7,0.14) .. (0.45,0.14);
 \draw[prof] (1.2,-0.15) .. controls (1.0,-0.12) and (0.7,-0.14) .. (0.45,-0.14);
 \draw[prof] (0.45,-0.14) arc[start angle=-90,end angle=90,x radius=0.05,y radius=0.14];
 \draw[line width=0.4pt] (0.45,0.14) arc[start angle=90,end angle=270,x radius=0.05,y radius=0.14];
 \end{scope}
 \node[lab] at (-1.9,-1.10) {2-sphere (zero section)};
 \draw[->,>=stealth,line width=0.4pt] (-2.2,-0.95)--(-2.43,-0.17);
 \node[lab,align=center] at (0,-2.0) {the Hopf fibre circle shrinks to zero\\on the zero section};
 \node[lab] at (0,-2.75) {\scriptsize dashed: $g_T$ ($t=T$); solid: small $t>T$};
\end{scope}
\begin{scope}[shift={(7.0,-5.2)}]
 \node[ttl] at (-3.1,2.45) {(d) $t>T$, continuation B};
 \node[lab,anchor=north west,align=left] at (-3.1,1.9) {cap model: Bryant soliton\\modulo $\mathbb Z_k$};
 \begin{scope}[shift={(-2.9,0)}]
 \draw[axis] (-0.3,0)--(5.8,0);
 \draw[line width=0.5pt,dash pattern=on 2pt off 2pt] plot[domain=0:5.8,samples=50]({\x},{1.6*(\x/5.8)^1.5});
 \draw[line width=0.5pt,dash pattern=on 2pt off 2pt] plot[domain=0:5.8,samples=50]({\x},{-1.6*(\x/5.8)^1.5});
 \draw[prof] plot[domain=1.2:2.0,samples=12]({\x},{1.6*(\x/5.8)^1.5});
 \draw[prof] plot[domain=1.2:2.0,samples=12]({\x},{-1.6*(\x/5.8)^1.5});
 \draw[prof] (1.2,0.15) .. controls (0.9,0.1) and (0,0.2) .. (0,0);
 \draw[prof] (1.2,-0.15) .. controls (0.9,-0.1) and (0,-0.2) .. (0,0);
 \fill (0,0) circle (2.2pt);
 \end{scope}
 \node[lab] at (-1.9,-1.10) {orbifold point of order $k$};
 \draw[->,>=stealth,line width=0.4pt] (-2.4,-0.95)--(-2.88,-0.1);
 \node[lab,align=center] at (0,-2.0) {the cap closes up smoothly\\on the cover $S^4$};
 \node[lab] at (0,-2.75) {\scriptsize dashed: $g_T$ ($t=T$); solid: small $t>T$};
\end{scope}
\end{tikzpicture}
}
\caption{The two fillings, drawn schematically. Each interior position
along the horizontal axis represents a lens space $L(k,1)$. In (a) the
two edges represent the same orbit on the circle. In (b) the completion
of the regular band at time $T$ has two distinct tips $p_\pm$. Panels
(c) and (d) show one end at a small positive age (solid) against the
time-$T$ horn (dashed). In (c) only the circle fibres shrink to zero
at the end, leaving a two-sphere. In (d) the full lens space shrinks
to an orbifold point.}
\label{fig:continuations}
\end{figure}

\newpage
\topic{The singular slice}
Write $X_t$ for the time-$t$ slice of either continuation.
In both continuations, $X_T$ is the completion of $(0,2\pi)\times P_k$
in the intrinsic distance of $g_T$. Measuring arclength $r$ from the
end $\theta=0$, we have
\[
       g_T=\dd r^2+\rho(r)^2\gamma_k,\qquad 0<r<2\ell.
\]
Since the diameters of the cross sections tend to zero at both ends,
we add just one point at each end, which we denote by $p_+$ at $r=0$
and $p_-$ at $r=2\ell$. These two points are distance $2\ell$ apart.
Indeed, $r$ is $1$-Lipschitz, and for any fixed $q\in P_k$ the curve
$r\mapsto(r,q)$ has length $2\ell$.

On the other hand, before time $T$ we could pass from $(\eps,q)$ to
$(2\pi-\eps,q)$ along the short arc through the zero slice, keeping
$q\in P_k$ fixed. The length of this path tends to zero as we first
let $t\uparrow T$ and then $\eps\downarrow0$. Thus the distance limit
from below identifies the two tips. Compare Bamler \cite[Example~4.37]{compact}.

For $x\in X_t$ and $0\le s\le t$, denote by $\nu_{x;s}$ the conjugate
heat kernel based at $x$, regarded as a probability measure on $X_s$.
In each continuation,
\begin{equation}\label{eq:equal}
             \nu_{p_-;s}=\nu_{p_+;s}\qquad(0\le s<T).
\end{equation}

Furthermore, the isometry in the theorem respects the markings,
carries the slice volumes and conjugate heat kernels of A to those
of B, and identifies their continuous heat densities pointwise for
$0\le s<t\le T$.

\topic{The two fillings}
The map $[z]\mapsto z^{\otimes k}$ identifies the circle bundle
in the introduction with the unit circle bundle of $\OO_{\CP^1}(-k)$.
See Figure~\ref{fig:continuations}. In fact no slice of B after $T$
is homeomorphic to a closed smooth four-manifold. A small sphere about either pole in $S^4$
descends to a copy of $L(k,1)$. Join two distinct points of the same
$\Z_k$-orbit on this sphere by a path. Its projection is a loop which
cannot be contracted away from the two poles, since its lift is not closed.
We can find such a loop in every neighborhood of the pole. If the pole
had a neighborhood homeomorphic to an open four-ball, we could take it
small enough to miss the other pole. Removing its center would leave
a simply connected space, a contradiction.

Haslhofer proposed inserting Appleton's solitons into the construction of
Angenent, Caputo and Knopf \cite{ack}. For B compare Carson
\cite[\S1.5.4]{carson}. Both fillings appear for certain K\"ahler cones
in Feldman, Ilmanen and Knopf \cite[Theorem~1.4 and p.~175]{fik},
using also an expander of H.-D.~Cao. In our examples, the singular
metric arises from a smooth Ricci flow on a closed manifold, and the
caps are modeled on steady solitons at a scale smaller than the
parabolic scale.

\section{The solution concept}\label{sec:formal}
In Definition~1.4 of \cite{has}, Haslhofer requires a metric Ricci
flow to satisfy the partial regularity properties in Bamler
\cite{structure}. We explain what we take this to mean for a single
flow. For example, we require the existence of tangent flows at each
point of positive time. Other results in \cite{structure}, such as
Theorems~2.5, 2.10 and 2.14, concern sequences of flows. Section~6 of
the accompanying \emph{Guide to the proof} and its appendix give the
precise statements we verify and compare them with \cite{structure}.

Write $d_t$ for the distance on $X_t$. A family of probability
measures $\mu_t$ on $X_t$ is a conjugate heat flow if
$\mu_s=\int\nu_{x;s}\,\dd\mu_t(x)$ whenever $s<t$ are in its time domain.
Both continuations are future-continuous \cite[Definition~4.25]{compact}.
This means that for every such family of finite variance, the mean
distance between two independent samples from $\mu_t$ is
right-continuous in $t$.
With $H_4=4+3\pi^2/2$ we have, for $s<t$ and $x,y\in X_t$,
\[
 \iint d_s(u,v)^2\,\dd\nu_{x;s}(u)\,\dd\nu_{y;s}(v)
 \le d_t(x,y)^2+H_4(t-s).
\]
For $x\in X_t$ and $0\le s<t$, we call $\tau=t-s$ the backward
time lag. Write $\mathcal N_x(\tau)$ for the pointed Nash entropy
computed from $\nu_{x;t-\tau}$ on $X_{t-\tau}$. Compare Cao,
Hamilton and Ilmanen \cite{chi}. In each continuation there is a
constant $Y$ such that $\mathcal N_x(\tau)\ge -Y$ for every
$x\in X_t$ and $0<\tau\le t$. For $0<t<T+L$, the regular part $\mathcal R_t$ consists of the
points covered by four-dimensional Ricci flow charts in the sense of
Bamler \cite[Definition~9.11]{compact}. Such a chart identifies a spacetime
neighborhood with a smooth Ricci flow, respecting the local distances
and the heat and conjugate heat equations. Bamler makes this definition
for time intervals open on the left. At $t=0$ we set
$\mathcal R_0=X_0$, with its given smooth metric. In both examples
the scalar curvature has a positive lower bound on the regular part,
including the initial slice.

We take the individual-flow conclusions of
\cite[Theorems~2.3, 2.4(a)--(d), 2.6, 2.8, 2.11 and Addendum~2.7]{structure}
in the forms given in the guide, with the models and tests specified
there and constants allowed to depend on the flow. We include eleven
estimates of the kind used by Choi and Haslhofer \cite{ch} and
Haslhofer \cite{has} and the further properties in Section~6 of the
guide. We make no assertion that either continuation arises as a
noncollapsed limit of smooth closed Ricci flows through $T$. We fix both
continuations, their conjugate heat kernels, volume measures and heat
densities before choosing any upper time limit $T<c<T+L$. For each such
$c$ we verify the estimates on the indicated time intervals. The constants
and auxiliary choices may depend on $c$.

\topic{Tangent flows}
Fix $x\in X_t$ with $0<t<T+L$. Multiply distances by $r^{-1}$ and write
$u=(s-t)/r^2$ for the rescaled time. Given any sequence of positive
scales $r_i\to0$, we can pass to a subsequence along which the rescaled
flows, together with the conjugate heat kernel based at $x$, converge
locally on $-\infty<u<0$ in the sense of the guide. We take the
$H_4$-concentrated, future-continuous limit with full support on
these times. We call it a \emph{tangent flow} at $x$. In our examples
it is unique up to isometry.
\begin{center}
\small\setlength{\tabcolsep}{8pt}\renewcommand{\arraystretch}{1.21}
\begin{tabular}{@{}lll@{}}\hline
Point & Tangent flow & $\lim_{\tau\downarrow0}\mathcal N_x(\tau)$\\ \hline
Regular & Flat $\R^4$ & $0$\\
Either tip at $T$ & Shrinking $\R\times P_k$ &
 $\log(2\sqrt\pi/k)-3/2$\\
Either pole of B after $T$ & Flat cone $\R^4/\Z_k$ & $-\log k$\\ \hline
\end{tabular}
\end{center}
For instance, at any fixed time after $T$, a point on the zero section
in A has tangent flow $\R^4$. To see Appleton's soliton we let the time
$T+a$ approach $T$ and rescale the metric by $\lambda(a)^{-1}$. The same
distinction applies to the Bryant soliton on the cover of B.

\topic{Approximation by closed Ricci flows}
Fix a tangent flow in the table. There is a constant $B_0$ such that,
for every $U>1$ and $\eps>0$, we can approximate it on $[-U,0)$ by
a smooth Ricci flow on a closed connected four-manifold, based at a
point $z$ at time zero with $\mathcal N_z(1)\ge-B_0$. We may discard a
single set of times of measure at most $\eps^2$. At each remaining time $v$
we embed both slices isometrically in a common metric space and couple the
conjugate heat kernel from $z$ with the limiting heat measure on the tangent flow.
For every retained $u\le v$ the transport distance between the conjugate heat
kernels at $u$ of points paired at $v$ has mean at most $\eps$ under this same coupling.
See \code{ModelFacts.\allowbreak{}closedApproximation} for the models (Guide, p.~47)
and the passage to tangent flows (pp.~55--56). For the cone we use the
Gibbons--Hawking construction (p.~62). The closed flow may depend on the model, $U$ and $\eps$.

\begingroup\setlength{\abovedisplayskip}{5pt plus 1pt minus 1pt}\setlength{\belowdisplayskip}{5pt plus 1pt minus 1pt}\topic{The singular set}
Let $X$ denote either continuation. For $0<t<T+L$, the slice $X_t$ is
the completion of its regular part $\mathcal R_t$ in the intrinsic
distance. Fix $T<c<T+L$. We write
\[
 \Sigma_X(c)=\bigsqcup_{0<t<c}(X_t\setminus\mathcal R_t)
\]
for the singular set in spacetime over $(0,c)$. Thus $\Sigma_{\mathrm A}(c)$
consists of the two tips $p_-$ and $p_+$ at time $T$. In $\Sigma_{\mathrm B}(c)$
we also have the two orbifold points at each time $T<t<c$.
For the covering and tangent flow assertions of
\cite[Theorem~2.8]{structure} we take
\[
 \Sigma_0=\varnothing,\qquad\Sigma_1=\{p_-,p_+\},\qquad
 \Sigma_2=\Sigma_X(c).
\]
We specify these sets directly and verify the required estimates
for them. We do not use a general criterion for splitting off
Euclidean factors to define them.

The distance $d_t$ compares points of a single time slice. To compare
points at different times, we run their conjugate heat kernels back
to a common slice and measure the distance between the resulting
probability measures.

Let $\mu$ and $\nu$ be probability measures on a complete separable metric space
$(Y,d)$. A \emph{coupling} of $\mu$ and $\nu$ is a probability measure
$\pi$ on $Y\times Y$ such that
\[
 \pi(E\times Y)=\mu(E),\qquad \pi(Y\times E)=\nu(E)
\]
for every Borel set $E\subset Y$. For each pair $(u,v)\in Y\times Y$
the cost of pairing $u$ with $v$ is their distance $d(u,v)$. The
Wasserstein distance of order one is the infimum of the average cost
over all couplings $\pi$ of $\mu$ and $\nu$,
\[
 W_1(\mu,\nu)=\inf_\pi\int_{Y\times Y}d(u,v)\,\dd\pi(u,v).
\]
For example, if $\delta_u$ and $\delta_v$ are the unit point masses at
$u$ and $v$, their only coupling puts all its mass at $(u,v)$. Hence
$W_1(\delta_u,\delta_v)=d(u,v)$.

For $x\in X_t$ and $0<r^2\le t<c$, we take $Y=X_{t-r^2}$ with its
slice distance. The ball $P^*(x;r)$ consists of the points $y\in X_s$,
$0\le s<c$, such that
\[
 |s-t|\le r^2\qquad\text{and}\qquad
 W_1(\nu_{x;t-r^2},\nu_{y;t-r^2})<r.
\]
By \eqref{eq:equal} the balls centered at the two tips coincide.
Thus one ball covers $\Sigma_{\mathrm A}(c)$ for all sufficiently
small $r$. The least number needed to cover
$\Sigma_{\mathrm B}(c)$ is of order $r^{-2}$. Indeed, each ball covers
at most $2r^2$ units of time, whereas $\Sigma_{\mathrm B}(c)$ meets
every slice between $T$ and $c$. This gives the lower bound. We prove
the matching upper bound with centers in $\Sigma_{\mathrm B}(c)$.

\par\endgroup\topic{Comparison with uniqueness}
Our initial metric has positive isotropic curvature. Indeed, it is
conformally flat and its scalar curvature is
$6(1-(\cos\theta)/4)/(\alpha+(1-\cos\theta)/2)$. In dimension four
the isotropic curvature of a conformally flat metric is one third of
its scalar curvature.

Haslhofer's uniqueness theorem \cite[Theorem~1.1]{singular} concerns
singular Ricci flows on manifold spacetimes. Each time slice of such
a flow is a smooth manifold, whereas every slice of B after $T$ has
two isolated orbifold points. Hamilton \cite[\S4.1]{ham} described how surgery at a quotient neck can produce such points. See also Chen, Tang and Zhu \cite{ctz} and Huang \cite[\S4]{huang}.

In A the obstruction is the canonical neighborhood condition. On any
bounded time interval, the rescaled geometry near points of sufficiently
large curvature must be arbitrarily close to that of a time slice of a
$\kappa$-solution. Let $K_{\min}$ denote the least sectional curvature.
The $\kappa$-solutions of \cite{singular} have nonnegative sectional
curvature. Consequently, along any sequence of points $x_j$ in this
interval with $|\Rm|(x_j)\to\infty$, we must have
\[
 \liminf_{j\to\infty}\frac{K_{\min}(x_j)}{|\Rm|(x_j)}\ge0 .
\]
On Appleton's steady soliton the zero section is a totally geodesic
round two-sphere of curvature $K_0>0$. The soliton potential is constant
there, so its Hessian vanishes in tangent directions. For a unit tangent
vector $e$ and a unit normal $n$, the sectional curvature $K(e,n)$ is
independent of the choice of $n$ by rotational symmetry. Hence
\[
 0=\Ric(e,e)=K_0+2K(e,n).
\]
Thus $K(e,n)=-K_0/2$. At the cap centers in A, smooth convergence
after rescaling implies that $\lambda(a)|\Rm|$ tends to a positive
limit as $a\downarrow0$. Hence $|\Rm|$ tends to infinity, while the
scale-invariant ratio $K_{\min}/|\Rm|$ tends to its strictly negative
value on the zero section.

\section{The metric left by the pinch}\label{sec:trace}
We first estimate how fast the cross sections shrink and how
arclength changes. For $0\le\tau<T$ write the metric as
$\phi^2\,\dd\theta^2+\psi^2\gamma_k$, where $\psi(\tau,\theta)$ is the
radius of the cross section at angle $\theta$. Let $s=s(\tau,\theta)$
denote arclength from $\theta=0$, so $\partial_s=\phi^{-1}\partial_\theta$.
With time derivatives taken at fixed $\theta$, the Ricci flow equation
becomes
\[
 \psi_\tau=\psi_{ss}-2(1-\psi_s^2)/\psi,\qquad
 \phi_\tau=3\phi\,\psi_{ss}/\psi .
\]
Compare Angenent and Knopf \cite{akmrl,akprecise} and, for periodic
necks, Isenberg, Knopf and \v Se\v sum \cite{iks}.

Put
$p=\psi_s$, $z=1-p^2$ and $j=\psi\psi_{ss}$. The tangential
and radial sectional curvatures are $z/\psi^2$ and $-j/\psi^2$,
respectively.
Write
$\mathcal D=\partial_\tau-\partial_s^2+(p/\psi)\partial_s$. Then
\[
 \mathcal D(z+j)=-8(p/\psi)^2(z+j),\qquad
 \mathcal D(z-j)=4j^2/\psi^2 .
\]
By \eqref{eq:initial}, $z+j$ and $z-j$ are both at least $3/4$ initially.
The maximum principle on the circle gives $z+j\ge0$ from the first
equation and $z-j\ge3/4$ from the second.

The second bound also controls the slope. At a spatial maximum or
minimum of $p$ we have $j=\psi p_s=0$, so $1-p^2\ge3/4$ there.
Thus $|p|\le1/2$ everywhere. Substituting in the evolution equation
gives $3\le-\partial_\tau\psi^2=4z-2j\le6$.

The waist stays at $\theta=0$. Indeed, $p$ vanishes at $0$ and $\pi$
by reflection, and $\mathcal Dp=2(z+j)p/\psi^2$ preserves $p\ge0$
between them. Since $|j|\le z\le1$, both sectional curvatures
are bounded in absolute value by $\psi(\tau,0)^{-2}$. Thus the flow
continues until the waist shrinks to zero. This happens in finite
time and
\[
        3(T-\tau)\le\psi(\tau,0)^2\le6(T-\tau),
\]
which gives the Type~I bound.

Finally, integrating the equation for $\phi$ gives
$0\le s_\tau\le3/(2\psi(\tau,0))$ for $0\le\theta\le\pi$.
This is integrable in time. Thus each cross section has a limiting
arclength $x=x(\theta)$, with $s=x+O(\sqrt{T-\tau})$.

\topic{The profile near each end}
Let $\rho(x)$ be the radius at time $T$ of the cross section at
arclength $x$ from one end. On the shrinking cylinder every cross
section would disappear at $T$. To determine $\rho(x)$ we need the
first correction to the cylinder, and we need it on a growing interval. Put
\[
 d=T-\tau,\qquad r=-\log d,\qquad \sigma=s/\sqrt d,\qquad
 U=\frac{\psi^2}{4d}-1 .
\]
Thus $U=0$ on the shrinking cylinder. We estimate
$w=U_\sigma/\sigma$, the derivative of $U$ with respect to
$\sigma^2/2$. It extends smoothly across the waist by symmetry.

A logarithmic bound on $j$ controls $w$. Put $R=\sqrt{1+\alpha}$
and $h=1+\log(R/\psi)$. At a spatial maximum of $hj>1$,
$\psi^2\mathcal D(hj)\le2j(1-hj)<0$. Thus on the whole circle
\[
  hj\le C_\alpha=\max\bigl\{1,\tfrac14(1+\log(R/\sqrt\alpha))\bigr\}
\]
by the initial bound $j\le1/4$. For $0<\sigma\le(M+1)\sqrt r$ the
slope bound gives $\psi\le\sqrt{6d}+s/2$, so $h\ge r/3$ for large $r$.
Since $\psi\ge\sqrt{3d}$, integrating $\psi_{ss}=j/\psi$ twice from
the waist gives $p\le Cs/(r\sqrt d)$ and $\psi\le C_M\sqrt d$.
Thus $0\le w=\psi p/(2s)\le C_M/r$.

The equation for $w$ is a diffusion equation with drift. For bounded
$\sigma$ its reaction term is $-2w^2$ up to an error of order $w/r^2$.
Compare Mahmoudian \cite[Lemma~2.2]{mahm}. This suggests comparison
with the positive solutions of $a'=-2a^2$, namely $a(r)=1/(2r+C)$.

Fix $M>0$. We perturb these solutions to obtain upper and lower
barriers on $0\le\sigma\le(M+1)\sqrt r$. A quadratic correction
controls the growing error away from the waist. A second correction
enforces the comparison at the moving endpoint and is exponentially
small on $0\le\sigma\le M\sqrt r$. The maximum principle gives $w\sim1/(2r)$ uniformly on the
smaller interval. At the waist $U_r=U+w$, and boundedness of $U$
there gives $U(0,r)\sim-1/(2r)$. Integrating $U_\sigma=\sigma w$
now gives
\[
 U=\frac{\sigma^2-2}{4r}+o\left(\frac{1+\sigma^2}{r}\right)
       \qquad (|\sigma|\le M\sqrt r).
\]

To see why the interval matters, fix a small $\eps>0$ and follow the
cross section of limiting arclength $x$ until
$d=\eps x^2/\log(1/x)$. As $x\downarrow0$, $s\sim x$ and
$r\sim2\log(1/x)$, so $\sigma$ is of order $\sqrt r$.
Taking $M$ large enough for this $\eps$, we see that the correction contributes $s^2/r\sim x^2/(2\log(1/x))$ to
$\psi^2$. The cylindrical term is only $4d$, and the remaining
decrease in $\psi^2$ is at most $6d$. Letting $\eps\downarrow0$
gives the first of the following asymptotics near either end.
\begin{equation}\label{eq:horn}
  \rho^2\sim\frac{x^2}{2\log(1/x)},\qquad
  (\rho^2)'\sim\frac{x}{\log(1/x)},\qquad
  (\rho^2)''\to0 .
\end{equation}
By monotonicity and reflection, $\rho$ is positive away from the waist.
The curvature bound then gives smooth convergence on compact subsets
there. Near the waist the maximum principle gives $j\ge-4p^2$
(see the guide), so $\rho^5$ is convex near each end. Bounding its
derivative by secant slopes between $x$ and $(1\pm\delta)x$ gives
the second asymptotic and hence $\rho'\to0$. Now pass both bounds
on $j$ to the limit at each fixed $x>0$ near the end to get
\[
 -4(\rho')^2\le\rho\rho''\le\frac{C_\alpha}{1+\log(R/\rho)} .
\]
Thus $(\rho^2)''=2(\rho')^2+2\rho\rho''\to0$.
Compare \cite{akprecise,ack}.

\section{Opening both ends}\label{sec:caps}
Lift $g_T$ to $(0,2\pi)\times S^3$, which we identify with $S^4$
minus its two poles. We construct a rotationally symmetric Ricci flow
on $S^4$ converging to this lifted metric on compact sets away from
the poles. Taking the quotient by $\Z_k$ gives B. The same construction
will supply the exterior of a reference metric for A.

In the construction of the caps, $t$ denotes the time elapsed since $T$.
Near a pole let $s$ be arclength from the pole
and $b$ the radius of the spherical cross section. Where $b$ is
increasing in $s$, use $y=b^2$ as a coordinate and put $v=b_s^2$.
At fixed $y$ we have \cite[\S2.2]{ack}
\begin{equation}\label{eq:round}
 v_t=4yv v_{yy}-2yv_y^2+4v_y+4v(1-v)/y .
\end{equation}
The limiting metric at $T$ gives $v_0(y)=\rho'(x)^2$ for $y=\rho(x)^2$,
so $v_0(y)\sim1/\log(1/y)$ by \eqref{eq:horn}. The linear equation
$v_t=4v_y+4v/y$ transports $yv$ along lines of constant $y+4t$. This predicts
\[
 v(y,t)\simeq\frac{y+4t}{y}\,v_0(y+4t)
 \sim\frac{4t}{y|\log t|}\qquad (t/|\log t|\ll y\ll t).
\]
Matching this expression with the Bryant tail $4\lambda/y$
predicts the scale $\lambda(t)=t/|\log t|$ in \eqref{eq:lambda}.
Compare \cite[\S4]{ack} and \cite[(5)]{carson}.

We smooth the metric near both poles
and obtain estimates independent of the smoothing. Angenent, Caputo
and Knopf \cite{ack} treat the case of a smooth opposite pole.
Here we need the estimates at both ends simultaneously.

Upper and lower barriers built from Bryant's profile determine the
limit of $v$ at $y=\lambda(t)u$ for fixed $u>0$. However, the lower
barrier is strictly below one at the pole, so it gives no uniform bound
on the tangential curvature $(1-v)/y$. The maximum principle and a second
lower barrier, equal to one at the pole, give $0\le1-v\le Cy/\lambda(t)$.
A weighted maximum principle applied to $1-v+bb_{ss}$ then bounds
its absolute value by $Cy/\lambda(t)$, controlling the radial
curvature $-b_{ss}/b$.

The resulting bound $|\Rm|\le C/\lambda(t)$ gives us a subsequential
limit on $S^4$ as the smoothing is removed. The action of $\Z_k$
preserves this flow, fixes the two poles and is free elsewhere.
The profile comparison and local derivative estimates then yield smooth
pointed convergence to Bryant after rescaling about either pole.

\topic{The smooth caps}
Write the Appleton metric as
$\dd s^2+a^2\eta^2+b^2g_{\rm hor}$, where $s$ is arclength
from the zero section, $\eta$ is the Hopf connection form and
$\eta^2+g_{\rm hor}$ is the unit round metric on the sphere cover.
Only the circle fiber collapses at $s=0$. Smoothness requires
$a'(0)=k$. For now, fix the scale by setting $b(0)=1$.

To match a round end we need $a/b\to1$ as $s\to\infty$.
Following Appleton \cite[\S7]{app}, we use a \emph{shooting argument}.
For a soliton potential $F$ with $\Ric=\nabla^2 F$, we vary $q=-F''(0)$ and solve outward
from the zero section. For all sufficiently negative $q$ the
solution exists for every $s\ge0$. Let $q_*$ be the right endpoint of
the largest interval of such parameters extending to $-\infty$. We show that at $q_*$ the
solution still exists for all $s\ge0$ and that $a/b\to1$. We use
$2/k<1$ to rule out a global solution at $q=0$.

Since $q_*$ is precisely Appleton's choice, uniqueness for this initial
value \cite[Theorem~2.1]{app} and ordinary uniqueness for $s>0$ identify
the profile up to scale. In fact, by independent work of
Ribeiro and Tran \cite[Theorem~6.1]{rt}, Deng and Wang
\cite[Corollary~1.4]{dw} and Law \cite[Theorem~1.1]{law},
the complete noncollapsed steady gradient Ricci soliton in Appleton's
ansatz on this bundle is unique up to scaling and isometry.
For Bryant we use rotational uniqueness \cite[Lemma~17]{ack}.
The identifications with the named solitons are separate from the Lean proof.

To construct A we first build an approximate solution on the double.
Fix a rotationally symmetric Ricci flow on $S^4$ obtained by the
preceding construction from the lift of $g_T$. We do not need this
flow to coincide with the one used for B. Away from the poles, its
$\Z_k$-quotient is a smooth Ricci flow on $(0,2\pi)\times P_k$
converging to $g_T$ on compact sets as $t\downarrow0$.

For each sufficiently small $t>0$, keep the middle of this band
and replace each end by a truncated copy of Appleton's soliton
scaled by $\lambda(t)$. To join the two metrics, first rescale both by
$\lambda(t)^{-1}$. On each overlap identify the cross sections
by matching the coefficient $u$ of $g_{\rm hor}$. Thus $u=b^2$
on Appleton's soliton in the normalization of the theorem and $u=y/\lambda(t)$ on the
rescaled quotient. Denote these metrics in the common coordinates
by $G_{\rm cap}$ and $G_{\rm ext}$, respectively.

Choose a smooth cutoff $\chi\colon[0,\infty)\to[0,1]$ equal to one
on $[0,1]$ and zero on $[2,\infty)$. On the annulus $U\le u\le2U$,
where $U=U(t)$, take the rescaled reference metric to be
\[
 G_*=\chi(u/U)\,G_{\rm cap}+\bigl(1-\chi(u/U)\bigr)\,G_{\rm ext}.
\]
This agrees smoothly with $G_{\rm cap}$ for $u\le U$ and
$G_{\rm ext}$ for $u\ge2U$. We use the same weights for the
drift vector fields in the two evolution equations.

We use Bryant's soliton to compare the two metrics on the overlap.
Far out, Appleton's profile and drift agree with Bryant's up to
$o(u^{-p-1})$, with the needed derivatives, for the power $p$ below.
On the sphere cover, the rescaled exterior converges to Bryant on
each fixed annulus. We let $U(t)$ tend to infinity slowly enough
that the error, with the required derivatives, is at most
$e^{-3U}$ on the moving annulus, with $e^{3U}\le|\log t|$ and
$-1\le tU'(t)\le0$.

In rescaled time $\dd\tau=\dd t/\lambda(t)$, let $E$ be the error
in the evolution equation for this reference metric. On the steady
part the error is of order $\dot\lambda=\dd\lambda/\dd t$.
On the overlap the exterior time derivative cancels by the flow
equation. The remaining terms satisfy
\[
 \sup_{0<t\le t_0,\;u\le2U(t)}(1+u)^{p+1}|E|\to0
 \qquad(t_0\downarrow0).
\]

\section{An estimate uniform in the starting age}\label{sec:estimate}
Start Ricci--DeTurck flow \cite{det} on the double at age $\eps>0$
from the reference metric. In rescaled units let $H$ be the solution minus
that reference. Initially $H=0$. For fixed $t>0$ the rescaled time from $\eps$
to $t$ tends to infinity as $\eps\downarrow0$. We need an estimate
independent of $\eps$.

We estimate $H$ on two overlapping regions. The exterior estimate
gives decay as we move away from a cap. We use this decay at the
boundary of a larger cap to control $H$ all the way back to the
zero section.

Work on an interval $[\eps,t_0]$ where $|H|$ stays below a small
fixed threshold. Use a fixed cutoff on each regular collar to extend
$y$ over the compact middle, smoothly and positively up to $t=0$
in fixed band coordinates. Put $u=y/\lambda$. Fix $p\ge2$ sufficiently large, then
$r_0$ large. For $S>r_0$ let $M=\sup_{u\le S}|H|$, taking both
caps and the whole time interval. We prove
\begin{align}
 |H|&\le (M+e(t_0))(r_0/u)^p\quad(u\ge r_0),
                    & e(t_0)&\to0, \label{eq:outer}\\
 M&\le C_0(1+S)\sup_{u=S}|H|+C_S\sup_{t\le t_0}\dot\lambda(t).
                    && \label{eq:inner}
\end{align}
At $u=S$ the first estimate gains a factor of $S^{-p}$ while
the second loses only $1+S$. In fact, substituting \eqref{eq:outer}
into \eqref{eq:inner} gives
\[
 M\le C_0(1+S)(r_0/S)^p M+o(1)\qquad(t_0\downarrow0).
\]
Since $C_0$ is independent of $S$, we can fix $S$ so that the
coefficient of $M$ is less than $1/2$. Thus $M\to0$ uniformly in $\eps$.

For \eqref{eq:outer} compare $|H|^2$ with a constant times $w^2$,
where $w=(r_0/u)^p$. On the steady end $\nabla f$ and $\nabla u$
both point outwards and $-(\Delta+\nabla_{\nabla f})w\sim4pw/u$.
The matching estimates preserve this gain on the overlap.
On the round collar, in fixed band coordinates,
\[
 \frac{(\partial_\tau-\Delta_{G_*})w}{w}
 =p\dot\lambda+\frac{4p}{u}(1-pv).
\]
Since $u|\Rm|$ is bounded, take $p$ large, then the collar thin
and $r_0$ large so that $pv<1/2$. On the compact middle
$\partial_\tau\log w=p\dot\lambda-p\lambda\partial_t\log y$.
The first term dominates all $O_p(\lambda)$ costs there since
$\dot\lambda/\lambda=(1+1/|\log t|)/t$.

\topic{The order on tensors}
It remains to prove \eqref{eq:inner}. For small $t_0$, the rescaled
reference metric on $u\le S$ is Appleton's steady soliton. Its Ricci tensor $P$
is a natural candidate for a barrier, since it solves the stationary
linearized equation
\[
    \mathcal L P=0,\qquad \mathcal L=\Delta+\nabla_{\nabla f}+2\Rm .
\]
Here $\Rm$ acts on symmetric two-tensors. Compare Brendle \cite[\S4]{brn} and Brendle and Naff \cite[Appendix~B]{bn}.

There is a difficulty at the zero section. Since $\nabla f$ vanishes
along this two-sphere, $P(v,v)=\nabla^2 f(v,v)=0$ for every vector
$v$ tangent to it. A bound $|H(v,v)|\le C P(v,v)$ for all $v$
would therefore require the two rescaled metrics to induce
exactly the same metric on the zero section, however large we take $C$.

Instead, we use the symmetries of the flow. In an adapted
orthonormal frame $H$ is diagonal, with just three independent
entries, one each in the radial, circle and horizontal directions.
We take three fixed linear combinations of these entries as
coordinates $H_i$, and use the same coordinates for $P$.

We require two properties. First, each $P_i$ is positive
even at the zero section, so the bounds $|H_i|\le C P_i$ allow
an error in every direction. Second, away from the zero section,
the other two coordinates enter each linearized equation with
positive coefficients. We can therefore apply the maximum principle to
all three coordinates at once. See Hamilton
\cite[Theorem~4.3]{ham86} and Chow and Lu \cite{clu}. The same three coordinates work for every $k\ge3$. Section~4 of the guide gives the three
linear combinations and reduces the sign checks to five vertices
of a polytope using Law's variables \cite[\S\S2.3, 3.1]{law}.

\topic{The maximum principle}
Since $\mathcal LP=0$, comparison with $P$ leaves no room for the
errors. We multiply $P$ by a radial function between one and two,
equal to one at $u=S$. We choose the multiplier so that its negative second
derivative dominates the cross term involving $\nabla P$. The
resulting barrier $\Psi$ satisfies $(\mathcal L\Psi)_i<0$ for every $i$.

We need both this strict inequality and the signs of the coupling
terms to persist in the perturbed equation. While some coefficients
blow up at the zero section, all the singular terms in the reaction
matrix come from the circle direction. Under perturbation they
therefore acquire the same factor, the diffusion coefficient $q_1$
in that direction. Subtracting $q_1\mathcal L$ cancels them. The
remaining perturbation is uniformly small on the fixed cap.

Set $z_i=H_i/\Psi_i$. Dividing by the barrier turns the linear
coupling in the equation for $z_i$ into a sum of positive multiples
of $z_j-z_i$ with $j\ne i$. At any point where $z_i$ is largest
among the three ratios, each of these terms is nonpositive.
The strict inequality for $\Psi$ supplies a damping term.
The same argument applies to $-z_i$.

To each of these six functions we add the same term $\kappa|H|^2$.
This preserves their order and supplies a negative gradient square
to absorb the errors involving $\nabla H$. Take $\kappa$ large, then
the threshold for $|H|$ small. Away from the zero section, any test
$V=\pm z_i+\kappa|H|^2$ that is largest at the point in question
satisfies
\[
   (\partial_\tau-D_i)V\le-\delta_S V+C_S\dot\lambda,
   \qquad \delta_S>0,
\]
where $D_i$ is radial diffusion with drift.

The tests start at zero. Suppose one of them first reaches a
constant above both the boundary values and $C_S\sup\dot\lambda/\delta_S$.
Away from the zero section we would have $\partial_\tau V\ge0$
and $D_iV\le0$, whereas the right side is negative.

If first contact occurs on the zero section, take a sequence
of positive radii tending to zero at the contact time. Along a
subsequence one fixed test $V$ is largest. It is smooth and
even in arclength $s$ from the zero section. Since the circle radius $a(s)$
vanishes to first order, the singular term $(a'/a)V'$ tends to
$V''(0)\le0$. Passing to the limit gives the same contradiction.

On $u=S$ we have $\Psi_i=P_i\ge c/(1+S)$. Thus division costs
at most $(1+S)/c$ on the boundary. Returning from the ratios to
$H$ costs only a fixed factor, since $\Psi$ is uniformly bounded
and the change of coordinates is fixed. This proves \eqref{eq:inner}.

\topic{Passing to the limit}
Fix $S$ as above and decrease $t_0$ to exclude a first contact
with the threshold, uniformly in $\eps$. Local parabolic estimates
give continuation at positive ages and a diagonal limit as $\eps\downarrow0$.

On each compact subband the physical reference $\lambda G_*$
solves Ricci flow at small ages and joins the past smoothly.
In fixed band coordinates $\lambda H$ vanishes at its own starting
age $\eps$. Its local equation has no forcing, so all time derivatives
vanish there. Extend the difference by zero to earlier times on this patch. Interior estimates now apply across
age zero, where the limiting difference vanishes to all orders.
Undoing the gauge gives A. Following the physical gauge motion locally
from zero and then to one fixed positive age gives the marking.

\section{Conjugate heat kernels across the pinch}\label{sec:heat}
Write $X^+=X_T$. Let $X^-$ be the metric quotient obtained by identifying
the two tips and let $\pi:X^+\to X^-$ be the quotient map. As $t\downarrow0$
the slices at $T+t$ converge in distance to $X^+$. Indeed, on the sphere cover the backward distance distortion
on $(0,t]$ is at most $C\int_0^t\lambda(v)^{-1/2}\,\dd v=o(1)$
by second variation \cite[Lemma~8.3(b)]{per}. The inserted part in A
has diameter at most $C\sqrt\lambda(1+U)$ and volume at most
$C\lambda^2(1+U)^{5/2}$. The exterior estimate \eqref{eq:outer} controls the rest.
Smooth convergence on compact subsets of the band and the volume
evolution equation, together with the scalar lower bound, show that
no volume is lost at the ends.

Evolve a continuous function on $X_s$, $s<T$, by the heat equation up to $T$.
The gradient bound and the shrinking waist force the limiting values
at the two ends to agree. The limiting laws $\nu^-_{z;s}$ are thus indexed by
$z\in X^-$. Set $\nu_{y;s}=\nu^-_{\pi y;s}$ at $T$.
This proves \eqref{eq:equal}.

Now start conjugate heat at $x$ after $T$. Test against smooth functions
on the band that are constant near each tip, allowing the two constants
to differ. Since their Laplacians stay bounded, their integrals against
the conjugate heat kernels have limits as the earlier time decreases
to $T$. These functions are uniformly dense in $C(X^+)$, so we obtain
a probability measure $\nu^+_{x;T}$ on $X^+$. For fixed $x$ the
density stays bounded near $T$ by the conjugate maximum principle, so
neither tip carries mass. We define the kernel across the pinch by
\[
       \nu_{x;s}=\int_{X^+}\nu^-_{\pi y;s}\,\dd\nu^+_{x;T}(y)
          \qquad(s<T).
\]
The reproduction identity on each side now gives that identity at
every intermediate time. In B the bound on the mean squared distance
follows by choosing lifts realizing the quotient distance and using
that projection is $1$-Lipschitz. Across $T$ we integrate over two
independent intermediate points at $T$ to add the bounds.

For Bamler's sharp gradient estimate \cite[Theorem~4.1]{heat}, let
$\Phi$ be the distribution function of a centered Gaussian of variance
two. For $a>0$, over time $h$ a test $\Phi\circ f$ with
$\mathrm{Lip}(f)\le a^{-1/2}$ evolves to a constant or to $\Phi\circ F$
with $\mathrm{Lip}(F)\le(a+h)^{-1/2}$. At $T$ the estimate on $X^-$ pulls back under the $1$-Lipschitz map
$\pi$. On the later slices we use McShane's extension formula
\cite{mcs} to approximate Lipschitz data on $X^+$ with vanishing uniform
error. At $a=0$ we approximate measurable $[0,1]$-valued data by
continuous functions in $L^1$ for the sum of the two laws being
compared. The time gains on the two intervals therefore add. The distance and heat limits from above give future
continuity.

\topic{A lower entropy bound}
For a probability density $u^2$ with respect to slice volume
$\dd V$ and a backward time lag $a>0$, set
\[
 E=\int(4|\nabla u|^2+\Scal\,u^2)\,\dd V,\qquad
 \mathcal W=aE-\int u^2\log u^2\,\dd V-2\log(4\pi a)-4 .
\]
The Sobolev and Jensen inequalities on the initial slice give a
lower bound $\mathcal W\ge m$ whenever $0<a\le T+L$. By Perelman's
monotonicity \cite{per} this bound holds at every time $s<T$ for
$s+a\le T+L$. Compare Ye \cite{ye} and Zhang \cite{zhang}.

Fix $x$ at time $T+d$, with $0<d<L$, and now take $u^2$ to be
the density of $\nu_{x;T+d-a}$. On $0<a<d$ we have $E'\le-E^2/2$,
where the derivative is in $a$. Thus $aE\le2$, by integrating
$(1/E)'\ge1/2$ wherever $E$ is positive. In B we lift the density
to the sphere and divide by $k$ to preserve unit mass. The energies
agree and $\mathcal W$ downstairs is smaller by $\log k$.

As $a\uparrow d$, add a constant to $\Scal$ to make the integrand
of $E$ nonnegative and apply Fatou's lemma on the band. Unit mass at
$T$ allows us to subtract the same constant, giving $dE\le2$.
Since $u$ is bounded for fixed $x$ and
$\int_0^{r_0} r^{-2}\rho(r)^3\,\dd r<\infty$ in arclength $r$ from
either tip, logarithmic cutoffs have vanishing gradient cost.
Transport the resulting tests to slices just before $T$ and normalize,
keeping the lag $d$ fixed. Passing to the limit gives
\[
 m\le\mathcal W_T(u,d)\le\mathcal N_x(d),
 \qquad \mathcal N_x(a)=\mathcal W(u,a)-aE+2 .
\]
In fixed coordinates on compact subsets of the band the metric
derivatives agree at $T$ by the Ricci flow equation. The densities
extend smoothly across $T$ there by their common weak limit and
the local equation. The density bound extends into the past, so
the small volume near the tips gives continuity of entropy at $a=d$.
Use monotonicity of pointed Nash entropy \cite[Proposition~5.2]{heat}
at shorter lags and integrate $(a\mathcal N_x)'=\mathcal W$ on the
smooth past at longer lags. For base points at or before $T$ the energy
estimate applies directly.

\topic{The two tips}
Equation~\eqref{eq:equal} concerns conjugate heat kernels based at
the tips. Now fix $x$ at time $t>T$ and write $K(x,T,\cdot)$ for
the continuous density of $\nu_{x;T}$ with respect to volume on $X_T$.
Although each tip $p$ has zero mass, this alone does not determine
$K(x,T,p)$. We show that its value is zero. For $\delta^2<t-T$ and $d_T(p,y)<\delta$ on the band,
the Gaussian estimate and reproduction through $T+\delta^2$ give
\[
 K(x,T,y)\le C\delta^{-4}
  \int_{X_T}\exp(-d_T(p,z)/\delta)\,\dd\nu_{x;T}(z).
\]
The density is bounded for fixed $x$. In arclength $r$ from $p$
the volume element is $\rho(r)^3\,\dd r\,\dd V_{\gamma_k}$ and
$\rho(r)/r\to0$. Scaling $r=\delta v$ and using dominated convergence gives
$o(\delta^4)$ for the integral near the tip. The remainder decays
exponentially. Hence the right side tends to zero as $\delta\downarrow0$.
Continuity gives $K(x,T,p)=0$. Positivity on the band follows by local comparison with
a small multiple of $(1-|\xi|^2)^2$ in ball coordinates, decaying
sufficiently fast in backward time.

\section{What to check in Lean}\label{sec:verification}
The theorem in \code{Quotient\allowbreak{}Neckpinch.lean} is
\[
 \code{quotientNeckpinch\_complete\_one\_geometry}.
\]
It gives the complete conclusions for one choice of the geometric
data and two families of conjugate heat kernels, together with the
common isometry through $T$ and the separation at arbitrary later times.
The geometry and both families of conjugate heat kernels are fixed
before the cutoff $T<c<T+L$ varies.
The comparison charts may depend on the chosen compact sets, the number of
derivatives and the prescribed error.
The markings of the regular band stay fixed. The statement files
separate the geometric data, the interpretation of Definition~1.4
and the further conclusions.
The sketch explains the proof and sometimes takes a shorter route.

The two ancillary files are \code{QuotientNeckpinch-guide.pdf} and
\code{QuotientNeckpinch-lean.tar.gz}. The latter includes the sources,
notices, reading instructions and a verification procedure. It uses
Lean~4.35.0-rc3 \cite{lean}, Mathlib \cite{mathlib} and
\textsf{DifferentialGeometry}. The entry file requests axiom reports
for 42 declarations. The expected axioms for each are \code{propext},
\code{Classical.choice} and \code{Quot.sound}. The archive describes
how to export the proofs and check them in a fresh environment using
the same Lean kernel. To identify the exact sources, the SHA-256
digest of the compressed Lean archive is
\begin{center}
{\small\ttfamily 0f6c15d312d4f518ddc38225bcf662287c72ce9aeefe3e9ff266bdd190fb6635}
\end{center}

\topic{Sources and acknowledgments}
I want to thank my advisor Natasa Sesum for her support and patience throughout my time at Rutgers.

The guide gives further mathematical credits, including the sources
of the comparison arguments and the background to the heat estimates.
The formalization relies extensively on \textsf{DifferentialGeometry}
\cite{clq,poin,geo} by Yuan Liao, Ziyang Qin, Jui-Hui Chung,
Ayush Khaitan, Zhengyang Zhang, Hongzhou Lin, Zijian Zhang, Ligeng Zhu,
Peng Lu, Bennett Chow and contributors. The initial Sobolev argument
uses \textsf{DeGiorgi} by Scott Armstrong and Julia Kempe \cite{dg}.
The steady ODE argument uses work of Joseph Tooby-Smith and contributors
to \textsf{Tau Ceti}. The guide and the source notices identify further
contributions to the proof and the code.

\topic{Use of AI}
I developed the mathematics in close collaboration with publicly
available AI models from Anthropic and OpenAI. I used Claude, ChatGPT
and Codex extensively in formalizing the proof in Lean and in writing
this announcement and the accompanying guide. I take responsibility
for this work.

\end{document}